\documentclass[reqno]{amsart}

\usepackage{setspace,enumitem,amsmath,amssymb,amsfonts,color,graphicx,bigints,hyperref}
\usepackage{tikz,array} %This package offers the ability to draw pictures
\usepackage{tikz-cd}

\usepackage[english]{babel}
\usepackage{amsthm}

\usepackage[backend=biber,style=alphabetic, citestyle=alphabetic, sorting = nty]{biblatex}
\theoremstyle{definition}
\newtheorem{theorem}{Theorem}[section]
\newtheorem{lemma}[theorem]{Lemma}

\newtheorem{proposition}[theorem]{Proposition}
\newtheorem*{remark*}{Remark}
\theoremstyle{definition}
\newtheorem{definition}[theorem]{Definition}
\newtheorem{remark}[theorem]{Remark}

\newtheorem*{theorem*}{Theorem}

\title{On the Existence of $N$-Koszul Artin-Schelter Regular Algebras}
\author{Abdourrahmane Kabbaj}
\address{Meta, Menlo Park, CA, USA}
\email{akabbaj@meta.com}
\date{\today}

\begin{document}

\begin{abstract}
We prove that the only $N$-Koszul Artin-Schelter regular algebras
with $N>2$ are the $3$-Koszul algebras of global dimension $3$.
\end{abstract}

\maketitle

\section{Introduction}

The only known examples of $N$-Koszul Artin-Schelter regular algebras with $N > 2$ are the $3$-Koszul algebras of global dimension $3$ classified by Artin and Schelter \cite{Artin1987}. If the finite GK dimension assumption is dropped, $N$-Koszul Artin-Schelter Gorenstein algebras of finite global dimension do exist for every $N$ \cite{Berger2006}. However for $N > 2$, these examples have exponential growth, and are therefore not Artin-Schelter regular. This observation motivated the study of the existence of $N$-Koszul Artin-Schelter regular algebras in \cite{Kabbaj2025}, where, under the additional hypothesis that the Hilbert series is that of a weighted polynomial ring, strong restrictions on the possible values of $N$ and on the global dimension were obtained. These results led to the following conjecture.

\noindent\textbf{Conjecture} (\cite{Kabbaj2025})\textbf{.}\label{conj1.1} Let $A$ be an $N$-Koszul graded algebra with $N > 2$ of finite global dimension $d$ whose Hilbert series is that of a weighted polynomial ring. If $\mathbb{K}_A$ has a finite free resolution, then $A$ is a $3$-Koszul Artin-Schelter regular algebra of global dimension $3$ classified in \cite{Artin1987}.

\begin{remark*}
It was brought to our attention by Silu Liu that Artin-Schelter regularity does not follow from the hypotheses of the conjecture. The plactic algebra on two generators is a non-Gorenstein (hence it is not Artin-Schelter regular) $3$-Koszul algebra of global dimension $3$ with Hilbert series $1/((1-t)^2(1-t^2))$ \cite[Section 4]{DuboisViolettePopov2002}. Nevertheless, the numerical conclusion $N = d = 3$ was the primary motivation for this conjecture.
\end{remark*}

Under the weighted polynomial Hilbert series hypothesis, Nakamura obtained the numerical conclusion $N = d = 3$ with an additional pole order bound \cite{Nakamura2026}, and Chen and Liu removed that bound \cite{ChenLiu2026}. In this paper, we prove the numerical conclusion for $N$-Koszul Artin-Schelter regular algebras without the weighted polynomial Hilbert series hypothesis. Throughout the paper, unless otherwise stated, we assume $N > 2$. Our main result is the following.

\theorem[Theorem~\ref{thm:main-restated}]\label{theorem1.1}
Let $A$ be an $N$-Koszul Artin-Schelter regular algebra of global dimension $d$ and GK dimension $m$. If $N > 2$, then $N = d = m = 3$. In particular, $\dim_{\mathbb{K}} A_1 = 2$ and $h_A(t) = \dfrac{1}{(1-t)^2(1-t^2)}$.

Before proceeding, we recall the definitions that will be used throughout the paper.

\definition\label{def1.2}(\cite{Berger2001}) Let $A = \bigoplus_{i=0}^\infty A_i$ be a connected locally finite graded algebra generated in degree one, with $A_1 \neq 0$. It is called an \textit{N-Koszul} graded algebra if the trivial $A$-module $\mathbb{K}$ has a minimal graded free resolution of the form:

\[\cdots \longrightarrow P^i \longrightarrow\cdots \longrightarrow  P^1\longrightarrow P^0 \longrightarrow \mathbb{K} \longrightarrow 0\]
for which $P^i \cong A(-\nu(i))^{\beta_i}$ for some $\beta_i$ and all $i \geq 0$, where

 \[
\nu(i) =
\begin{cases}
    \frac{i}{2}N, & \text{if $i$ is even}  \\
    \frac{i-1}{2}N +1, & \text{if $i$ is odd}
\end{cases}
\]
When $N = 2$, this definition coincides with that of $A$ being Koszul. By \cite{Berger2001}, an $N$-Koszul algebra admits an $N$-homogeneous presentation $A = T(V)/(R)$ with $V = A_1$ and $R \subset V^{\otimes N}$, and we use this presentation from Section $2$ onward.

\remark\label{remark:nonzero-relations}
Throughout this paper, when $N > 2$, we assume that $\beta_2 > 0$. Equivalently, the degree-$N$ defining relation space $R$ is nonzero. This excludes relation-free examples such as $\mathbb{K}[x]$, which satisfies Definition \ref{def1.2} for every $N$ because its minimal resolution of $\mathbb{K}$ has no terms in homological degree two or higher.

\definition\label{def1.3} A connected graded algebra $A = \bigoplus_{n=0}^\infty A_n$ is called an \textit{Artin-Schelter regular} algebra of dimension $d$, AS regular for short, if the following conditions hold:

\begin{itemize}

\item[(1)] $A$ has finite global dimension $d<\infty$;

\item[(2)] $A$ is Gorenstein; that is
         \begin{equation*}
   \text{ \underline{Ext}}_A^i(\mathbb{K},A)=
    \begin{cases}
        0 & \text{if } i\neq d\\
        \mathbb{K}(\ell) & \text{if } i=d
    \end{cases}
    \end{equation*}
    where $\mathbb{K}(\ell)$ denotes the trivial $A$-module $\mathbb{K}$ in degree $-\ell$, and the same holds on the right;

    \item[(3)] It has finite Gelfand-Kirillov dimension, GK dimension for short.

     \end{itemize}

For the remainder of the paper, by $N$-Koszul we strictly mean $N > 2$.

The proof is organized around two parts of the same minimal resolution. Sections $3$ and $4$ use its characteristic polynomial. After removing the common factor in its two residue classes, a norm-versus-moments argument forces $N = 3$ and GK dimension $3$. From the reduced characteristic polynomial, we then construct a rational function, which we use to determine the number of generators of $A$. Section $5$ returns to the tensor spaces underlying the resolution. Projections of cyclic modules obtained by killing a final letter bound the first overlap space, and grouping letters in pairs then bounds the resolution length.

\section{Preliminaries}

In this section, we review the basic notions and results on $N$-Koszul and AS regular algebras that will be used throughout.

Fix a field $\mathbb{K}$.  All vector spaces will be $\mathbb{K}$-vector spaces. An algebra $A$ is called  \textit{$\mathbb N$-graded} if $A = \bigoplus_{n=0}^\infty A_n$ such that $A_iA_j \subseteq A_{i+j}$ for all $i,j$. We say  $A$ is  \textit{locally finite} if $\dim_{\mathbb{K}} A_n <\infty$ for all $n$ and \textit{connected} if $A_0 = \mathbb{K}$. Lastly, we say that $A$ is \textit{generated in degree one} if $A$ is generated as an algebra by $A_1$. All algebras $A$ in this paper will be assumed to be  $\mathbb N$-graded, locally finite, connected,  and generated  in degree one. Write $A_+ = A_{\geq 1}$. We use $\mathbb{K}$ for the trivial module $A/A_+$ on the indicated side, and $M(a)_j = M_{j+a}$ for the grading shift. For every left-bounded locally finite graded $A$-module $M$, we define its \textit{Hilbert series} as the formal power series
\[  h_M(t) = \sum_{j\in \mathbb Z} (\dim_{\mathbb{K}}M_j)t^j.\]
The Hilbert series of a graded algebra $A = \bigoplus_{n=0}^\infty A_n$ is defined similarly.

\noindent By Definition \ref{def1.2}, the $i$th term of the minimal graded free resolution of $\mathbb{K}$ is generated in degree $\nu(i)$, which can equivalently be written as
\begin{equation}\label{eq2}
\nu(2j) = jN, \qquad \nu(2j + 1) = jN + 1.
\end{equation}
By Definition \ref{def1.3}, if $A$ is AS regular of dimension $d$, then its global dimension and GK dimension are finite and its graded Ext with coefficients in $A$ is zero outside homological degree $d$, where it is $\mathbb{K}(\ell)$ for some $\ell$, on both sides. In particular, neither the left nor the right graded socle of $A$ is nonzero when $d > 0$.

\noindent We also recall some notation for polynomials. Let $f(t)= a_0 + a_1t + \cdots + a_nt^n$ be a polynomial of degree $n$ with integer coefficients. The \textit{conjugate polynomial} of $f(t)$, denoted by $f^*(t)$, is the polynomial $f^*(t) =a_n + a_{n-1}t + \cdots + a_0t^n$. Another equivalent formulation for the conjugate is $f^*(t) = t^nf(t^{-1})$.  A polynomial $f(t)$ is called \textit{self-reciprocal} or \textit{anti-self-reciprocal} if $f(t) = f^*(t)$ or $f(t) = -f^*(t)$ respectively.

\noindent The following remark connecting the finite free resolution of the trivial module and its Hilbert series will play a crucial role in our work ahead.

\remark\label{remark2.1}
Let $A$ be an $N$-Koszul AS regular algebra of global dimension $d$ and GK dimension $m$. The Betti numbers $\beta_i$ below are finite by local finiteness of the minimal resolution. Taking Euler characteristics in the minimal graded free resolution of $\mathbb{K}$ gives $h_A(t) = \frac{1}{p(t)}$, where
\begin{equation}\label{eq3}
p(t) = \sum_i (-1)^i \beta_i t^{\nu(i)}
\end{equation}
is the characteristic polynomial of the trivial module. Moreover, $\beta_0 = \beta_d = 1$ and $\ell = \nu(d)$ by AS duality, $p(t)$ vanishes to order $m$ at $t = 1$\cite[Corollary 2.2]{Stephenson1997}, and $p(t) = (-1)^d p^*(t)$ \cite[Proposition 2.14(i)]{ArtinTateVandenBergh1991}, where $p^*(t)$ denotes the conjugate polynomial of $p(t)$.

We will also need the tensor spaces underlying the resolution. For an $N$-homogeneous presentation $A = T(V)/(R)$, put $W_m = V^{\otimes m}$ for $0 \leq m < N$ and
\begin{equation}\label{eq4}
W_m = \bigcap_{j=0}^{m-N} V^{\otimes j} \otimes R \otimes V^{\otimes (m-N-j)} \qquad (m \geq N).
\end{equation}
The component of degree $m$ of $A^! = T(V^*)/(R^\perp)$ is dual to $W_m$, since taking the annihilator of the sum of all degree-$m$ relation placements gives this intersection. By the construction of the minimal $N$-Koszul resolution, $\beta_i = \dim_{\mathbb{K}} W_{\nu(i)}$ \cite{Berger2001,Berger2006}. In particular, finite global dimension gives $W_m = 0$ for all sufficiently large $m$: indeed $\beta_{d+1} = 0$ gives $W_{\nu(d+1)} = 0$, and $W_{m+1} \subset W_m \otimes V$ for all $m$. We will use this restriction on the tensors, not only on their dimensions.

\section{The characteristic polynomial and the reduction to cubics}

Let $A$ be as in Theorem \ref{theorem1.1}. If $s = \dim_{\mathbb{K}} A_1 = 1$ or $d = 1$, then $A \cong \mathbb{K}[x]$, which is not $N$-Koszul for $N > 2$. Hence $d \geq 2$ and $s \geq 2$ throughout. In this section we prove that $N = 3$ and the GK dimension is $3$.

\lemma\label{lemma3.1}
Let $A$ be an $N$-Koszul AS regular algebra of global dimension $d$ and GK dimension $m$. Then both $d$ and $m$ are odd integers greater than or equal to three. That is, there exist positive integers $k$ and $a$ such that $d = 2k + 1$ and $m = 2a + 1$.

\begin{proof}
On the contrary, suppose that $A$ has even global dimension $d = 2k$. By \cite[Proposition 2.14(iii)]{ArtinTateVandenBergh1991}, $p(t)$ is a product of cyclotomic polynomials, hence is either self-reciprocal or anti-self-reciprocal. On the other hand, it follows from $N$-Koszulness that
\[
p(t) = 1 - \beta_1 t + \beta_2 t^N - \beta_3 t^{N+1} + \cdots - \beta_{d-1} t^{(k-1)N+1} + \beta_d t^{kN},
\]
where the $\beta_i$ are positive integers. Since $p(t)$ being anti-self-reciprocal would imply that $\beta_d = -1$, which is not possible, we conclude that $p(t)$ is self-reciprocal and thus $p(t) = t^{kN} p(t^{-1})$. Comparing the first and last gaps between consecutive exponents gives $N - 1 = 1$, so $N = 2$, which is a contradiction. Hence $d$ is odd. Moreover, $d \geq 2$ by the remark above, so $d \geq 3$ and $k \geq 1$.

Since $d$ is odd, it follows by \cite[Theorem 2.4]{KabbajMonotonic} that $m$ is odd as well. Finally, $m \neq 1$: otherwise, by \cite[Proposition 2.21(i)]{ArtinTateVandenBergh1991}, every pole of $h_A(t)$ is simple. The roots of $p(t)$ are roots of unity by \cite[Proposition 2.14(iii)]{ArtinTateVandenBergh1991}, so for a common multiple $T$ of their orders we have $p(t) \mid 1 - t^T$. Since $\deg p(t) = \nu(d) > 1$, the polynomial $(1 - t^T) h_A(t)$ has degree $T - \deg p(t) < T - 1$, giving $A_{T-1} = 0$ and hence $A_n = 0$ for all $n \geq T - 1$ by generation in degree one. Thus $A$ is finite dimensional, contradicting $m = 1$. Hence $m \geq 3$ and $a \geq 1$.
\end{proof}

\lemma\label{lemma3.2}
Let $A$ be an $N$-Koszul AS regular algebra of global dimension $d = 2k + 1$. Its characteristic polynomial takes the form
\begin{equation}\label{eq5}
p(t) = q(t^N) - tq^*(t^N), \qquad q(t) = \sum_{i=0}^k \beta_{2i} t^i.
\end{equation}
Let $g(t)$ be the monic rational gcd of $q(t)$ and $q^*(t)$. Then
\begin{enumerate}
\item[(1)] $g(t) = \prod_{i > 1} \Phi_i(t)^{n_i}$ for some nonnegative integers $n_i$, where $\Phi_i(t)$ denotes the $i$th cyclotomic polynomial; in particular, $g(t)$ is integral;
\item[(2)] $g(t)$ is self-reciprocal, that is, $g^*(t) = g(t)$;
\item[(3)] $g(0) = 1$.
\end{enumerate}

\begin{proof}
The displayed form of $p(t)$ follows from Lemma \ref{lemma3.1} and the reciprocity $p(t) = (-1)^d p^*(t)$ of Remark \ref{remark2.1}, comparing coefficients. Since $g(t)$ divides both $q(t)$ and $q^*(t)$, substituting $t^N$ shows that $g(t^N)$ divides both $q(t^N)$ and $q^*(t^N)$, and hence divides $p(t)$ as well. By \cite[Proposition 2.14(iii)]{ArtinTateVandenBergh1991}, $p(t)$ is, up to sign, a product of cyclotomic polynomials. If $\alpha$ is a root of $g(t)$ and $\zeta$ is an $N$th root of $\alpha$, then $\zeta$ is a root of $g(t^N)$ and hence of $p(t)$, so $\zeta$, and therefore $\alpha = \zeta^N$, is a root of unity. Furthermore, since $q(1) = \sum_i \beta_{2i} > 0$ and $g(t)$ divides $q(t)$, we have $g(1) \neq 0$. Since $g(t)$ is monic and every root of $g(t)$ is a root of unity different from $1$, the minimal polynomials of its roots give (1). Since $\Phi_i(t)$ is self-reciprocal with constant term one for every $i > 1$, (2) and (3) follow immediately from (1).
\end{proof}

\remark\label{remark3.3}
In the setting of Lemma \ref{lemma3.2}, define
\begin{equation}\label{eq6}
f(t) = \frac{q(t)}{g(t)}, \qquad p_0(t) = \frac{p(t)}{g(t^N)} = f(t^N) - tf^*(t^N), \qquad M = f(1).
\end{equation}
Since $g(t)$ is self-reciprocal, $q^*(t) = g(t)f^*(t)$, which gives the displayed form of $p_0(t)$, and $f(t)$ and $f^*(t)$ are relatively prime. Since $g(t)$ is monic and integral, $f(t)$ is integral as well. Since $q(0) = g(0) = 1$, we have $f(0) = 1$. Also $M \neq 0$, since $f(1) = 0$ would make $1$ a common root of $f(t)$ and $f^*(t)$. Furthermore, since $g(1) \neq 0$, $p_0(t)$ still has order $m = 2a + 1$ at $t = 1$ by Remark \ref{remark2.1}. Since $p(t) = 1 - st + O(t^N)$ and $g(t^N) = 1 + O(t^N)$, where $s = \dim_{\mathbb{K}} A_1 = \beta_1$, we have $p_0(t) = 1 - st + O(t^N)$. Finally, $s \geq 2$ by the remark at the beginning of this section. We will use $p_0(t)$ throughout Sections $3$ and $4$.

\lemma\label{lemma3.4}
In the setting of Remark \ref{remark3.3}, let $\zeta_j$ be a primitive $j$th root of unity that is a root of $p_0(t)$. Then $\gcd(j, N) = 1$, or $\gcd(j, N) = 2$ with $j \equiv 2 \pmod 4$. In particular, no odd prime divisor of $N$ divides $j$, and if $N$ is even then $4$ does not divide $j$.

\begin{proof}
If $f^*(\zeta_j^N) = 0$, then $p_0(\zeta_j) = 0$ gives $f(\zeta_j^N) = 0$, making $\zeta_j^N$ a common root of $f(t)$ and $f^*(t)$, contrary to coprimality. Hence $f^*(\zeta_j^N) \neq 0$. So $p_0(\zeta_j) = 0$ implies $\zeta_j = \frac{f(\zeta_j^N)}{f^*(\zeta_j^N)}$. Thus $\zeta_j \in \mathbb{Q}(\zeta_j^N)$, and therefore $\mathbb{Q}(\zeta_j) = \mathbb{Q}(\zeta_j^N)$.

Letting $\varphi$ denote Euler's totient function, we have $[\mathbb{Q}(\zeta_j) : \mathbb{Q}] = \varphi(j)$ and $[\mathbb{Q}(\zeta_j^N) : \mathbb{Q}] = \varphi\left(\frac{j}{\gcd(j, N)}\right)$. Since $\mathbb{Q}(\zeta_j) = \mathbb{Q}(\zeta_j^N)$, it follows that $\varphi(j) = \varphi\left(\frac{j}{\gcd(j, N)}\right)$. Passing from $j$ to $j/\gcd(j, N)$ divides out the common prime factors of $j$ and $N$ one at a time, and equality of the totients forces every such division to leave the totient unchanged. Dividing out an odd prime strictly decreases the totient, as does dividing out a factor of two when $4$ divides $j$; the only division that leaves the totient unchanged is dividing out a single factor of two when $j \equiv 2 \pmod 4$, since then $\varphi(j) = \varphi(j/2)$. This gives the stated restriction on $\gcd(j, N)$, and the final assertion follows at once.
\end{proof}

\proposition\label{prop3.2}
Let $A$ be an $N$-Koszul AS regular algebra of global dimension $d$ and GK dimension $m = 2a + 1$ with $a \geq 1$, and let $f(t)$, $p_0(t)$, and $M = f(1)$ be as in Remark \ref{remark3.3}. Then $N$ is either an odd prime or a power of two. Moreover, writing $v_p$ for the $p$-adic valuation, the exact norm comparison gives
\begin{equation}\label{eq7}
v_p(M) = \frac{2a}{p - 1} \quad (N = p \text{ odd prime}), \qquad v_2(M) = a \quad (N \text{ a power of two}).
\end{equation}

\begin{proof}
For any odd prime $p$ dividing $N$, write $\zeta_p$ for a primitive $p$th root of unity. By Lemma \ref{lemma3.4}, no root of $p_0(t)$ has order divisible by $p$. Writing $p_0(t) = \prod_\lambda (1 - \lambda t)$, where the $\lambda$ are the inverse roots with multiplicities, every $\lambda$ therefore has order coprime to $p$. Since the multiset of inverse roots is Galois invariant and $\lambda \mapsto \lambda^p$ permutes roots of unity of fixed order coprime to $p$, it permutes the inverse roots with multiplicities. Since $(\zeta_p^j)^N = 1$ and $f^*(1) = f(1) = M$, the values of $p_0(t)$ at $p$th roots of unity are multiples of $M$, so to determine $M$ we form the norm product $\prod_{j=0}^{p-1} p_0(\zeta_p^j t)$, which we can evaluate in closed form. Using $\prod_{j=0}^{p-1} (1 - \lambda \zeta_p^j t) = 1 - \lambda^p t^p$ gives
\begin{equation}\label{eq8}
\prod_{j=0}^{p-1} p_0(\zeta_p^j t) = \prod_\lambda (1 - \lambda^p t^p) = \prod_\lambda (1 - \lambda t^p) = p_0(t^p).
\end{equation}
If $p < N$, we compare coefficients of $t^p$ in (\ref{eq8}). On the left, since $p_0(t) = 1 - st + O(t^N)$ and $p < N$, the coefficient comes from the product of the linear terms and equals $-s^p$, since $\prod_{j=0}^{p-1} \zeta_p^j = 1$ for odd $p$. On the right, it is the coefficient of $t$ in $p_0(t)$, which equals $-s$. This gives $s^p = s$, which is impossible since $s \geq 2$. Thus if $N$ has an odd prime divisor, then $N = p$. We can now read off the $p$-adic valuation of $M$ from (\ref{eq8}). Divide both sides by $p_0(t)$ and let $t$ tend to one. On the left we obtain $\prod_{j=1}^{p-1} p_0(\zeta_p^j) = pM^{p-1}$, because $p_0(\zeta_p^j) = f(1) - \zeta_p^j f^*(1) = (1 - \zeta_p^j)M$ and $\prod_{j=1}^{p-1} (1 - \zeta_p^j) = p$. On the right, since $p_0(t)$ vanishes to order $m$ at $t = 1$ by Remark \ref{remark3.3}, it can be written as $p_0(t) = c(t - 1)^m + O((t - 1)^{m+1})$ with $c \neq 0$. Substituting $t^p$ for $t$ gives $p_0(t^p) = c(t^p - 1)^m + O((t^p - 1)^{m+1})$. Since $t^p - 1 = (t - 1)(t^{p-1} + \cdots + 1)$ and the second factor tends to $p$ as $t$ tends to one, we have $p_0(t^p) = cp^m(t - 1)^m + O((t - 1)^{m+1})$, and dividing by $p_0(t) = c(t - 1)^m + O((t - 1)^{m+1})$ gives $p_0(t^p)/p_0(t) = p^m + O(t - 1)$, which tends to $p^m$. Hence $pM^{p-1} = p^m$, that is, $M^{p-1} = p^{2a}$, which gives the first valuation.

Otherwise $N$ has no odd prime divisor, so $N$ is a power of two. In this case $4$ divides $N$, since $N > 2$. Write $\zeta_4$ for a primitive fourth root of unity. By Lemma \ref{lemma3.4}, no inverse root $\lambda$ has order divisible by $4$, so each $\lambda^2$ has odd order. Since $\{\lambda^2\}$ is Galois invariant and squaring permutes roots of unity of fixed odd order, the multisets $\{\lambda^2\}$ and $\{\lambda^4\}$ agree. As before, since $(\zeta_4^j)^N = 1$ and $f^*(1) = M$, the values of $p_0(t)$ at fourth roots of unity are multiples of $M$, so we form the norm product $\prod_{j=0}^{3} p_0(\zeta_4^j t)$. Using $\prod_{j=0}^{3} (1 - \lambda \zeta_4^j t) = 1 - \lambda^4 t^4$ gives
\begin{equation}\label{eq9}
\prod_{j=0}^{3} p_0(\zeta_4^j t) = \prod_\lambda (1 - \lambda^4 t^4) = \prod_\lambda (1 - \lambda^2 t^4) = p_0(t^2)p_0(-t^2).
\end{equation}
We can now read off the $2$-adic valuation of $M$ from (\ref{eq9}). Divide both sides by $p_0(t)$ and let $t$ tend to one. On the left we obtain $p_0(\zeta_4)p_0(-1)p_0(\zeta_4^3) = 4M^3$, because $p_0(\zeta_4^j) = (1 - \zeta_4^j)M$ for $j = 1, 3$ and $p_0(-1) = 2M$. On the right, the limit is $2^m \cdot p_0(-1) = 2^m \cdot 2M$. Here $p_0(-t^2)$ tends to $p_0(-1)$, and $p_0(t^2)/p_0(t)$ tends to $2^m$ by the same leading-term computation as in the odd prime case. Equating the two limits gives $4M^3 = 2^{m+1}M$. Canceling $M$ and using $m = 2a + 1$ gives $M^2 = 2^{2a}$, which is the other valuation.
\end{proof}

We are now ready to establish the divisibility obstruction that will be compared with the norm computation above.

\lemma\label{lemma3.3}
Let $A$ be an $N$-Koszul AS regular algebra of global dimension $d$ and GK dimension $m = 2a + 1$ with $a \geq 1$, and let $f(t)$, $p_0(t)$, and $M = f(1)$ be as in Remark \ref{remark3.3}. Then $N^a$ divides $M$. If $N = 3$ and $a \geq 2$, then $3^{a+1}$ divides $M$.

\begin{proof}
The idea is to convert the vanishing of $p_0(t)$ at $t = 1$ into relations among the coefficients of $f(t)$, and then to read the divisibility of $M$ off those relations. Put $f(t) = \sum_i f_i t^i$ and $\ell_0 = \deg p_0(t)$, so $\ell_0 \equiv 1$ modulo $N$. Set
\begin{equation}\label{eq10}
\xi_i = 1 - \frac{2Ni}{\ell_0}, \qquad \eta_i = i - \frac{N}{\ell_0}i^2, \qquad \sigma_j = \sum_i f_i \xi_i \eta_i^j.
\end{equation}

Write $r = \deg f(t)$, so $\ell_0 = Nr + 1$. Expanding $p_0(t) = f(t^N) - tf^*(t^N)$ gives
\[
p_0(t) = \sum_i f_i t^{Ni} - \sum_i f_i t^{N(r-i)+1}.
\]
Substitute $t = e^x$ and multiply by the centering factor $e^{-\ell_0 x/2}$. The two sums become
\[
e^{-\ell_0 x/2}p_0(e^x) = \sum_i f_i e^{(Ni - \ell_0/2)x} - \sum_i f_i e^{(N(r-i)+1 - \ell_0/2)x}.
\]
The exponents in the two sums are negatives of each other, since $N(r-i) + 1 - \ell_0/2 = \ell_0 - Ni - \ell_0/2 = -(Ni - \ell_0/2)$, and $Ni - \ell_0/2 = -\ell_0\xi_i/2$ by the definition of $\xi_i$. Pairing the $i$th terms therefore gives
\[
e^{-\ell_0 x/2}p_0(e^x) = \sum_i f_i\big(e^{-\ell_0 \xi_i x/2} - e^{\ell_0 \xi_i x/2}\big).
\]
Since $p_0(t)$ vanishes to order $2a + 1$ at $t = 1$, the left-hand side vanishes to order $2a + 1$ at $x = 0$, so its Taylor coefficients below $x^{2a+1}$ are all zero. Expanding the Taylor series of the exponentials on the right-hand side, the coefficient of $x^{2j+1}$ is $-\frac{2(\ell_0/2)^{2j+1}}{(2j+1)!}\sum_i f_i \xi_i^{2j+1}$. Comparing both sides, we conclude that
\[
\sum_i f_i \xi_i^{2j+1} = 0 \qquad \text{for } j < a.
\]
Since $\xi_i^2 = 1 - \frac{4N}{\ell_0}\eta_i$, expanding $\xi_i^{2j+1} = \xi_i\big(1 - \frac{4N}{\ell_0}\eta_i\big)^j$ by the binomial theorem rewrites the $j$th relation as
\[
0 = \sum_i f_i \xi_i^{2j+1} = \sum_{t=0}^{j} \binom{j}{t}\left(-\frac{4N}{\ell_0}\right)^t \sigma_t \qquad \text{for } 0 \leq j < a.
\]
This system is triangular with nonzero diagonal coefficients $\big(-\frac{4N}{\ell_0}\big)^j$, so induction on $j$ gives $\sigma_j = 0$ for $0 \leq j < a$.

We now express $M$ in terms of the $\sigma_j$, so that their vanishing gives the divisibility. Congruences below are in $\mathbb{Z}[1/\ell_0]$, which is legitimate since $\ell_0$ is coprime to $N$. The conclusions for the integer $M$ then hold in $\mathbb{Z}$. The series $\sum_{j \geq 0} \binom{2j}{j}w^j$ is the Taylor expansion of $(1 - 4w)^{-1/2}$. Taking $w = z - z^2$ gives $1 - 4w = (1 - 2z)^2$, so the series equals $(1 - 2z)^{-1}$. Multiplying by $1 - 2z$ gives $1$ exactly, and truncating the series after $b$ terms changes the result only by a multiple of $z^b$, since every omitted term contains a factor of $(z - z^2)^b$. Thus
\begin{equation}\label{eq11}
(1 - 2z) \sum_{j=0}^{b-1} \binom{2j}{j} (z - z^2)^j \equiv 1 \pmod{z^b}
\end{equation}
for every integer $b \geq 1$. Now substitute $z = \frac{Ni}{\ell_0}$. It follows by definition that $1 - 2z = \xi_i$ and $z - z^2 = \frac{N}{\ell_0}\eta_i$. Since $\ell_0$ is coprime to $N$ and the error term is a multiple of $z^b = (Ni/\ell_0)^b$, we conclude that the error term is divisible by $N^b$. Multiplying by $f_i$ and summing over $i$ turns the right-hand side into $M = \sum_i f_i$ and the left-hand side into a combination of the $\sigma_j$, giving
\begin{equation}\label{eq12}
M \equiv \sum_{j=0}^{b-1} \binom{2j}{j} \left(\frac{N}{\ell_0}\right)^j \sigma_j \pmod{N^b}.
\end{equation}

Since (\ref{eq12}) holds for every $b \geq 1$, letting $b = a$ and using the fact that $\sigma_j = 0$ for $0 \leq j < a$ yields $M \equiv 0 \pmod{N^a}$. Hence $N^a \mid M$.\\ For $N = 3$ and $a \geq 2$, take $b = a + 1$ instead. Then (\ref{eq12}) gives $M \equiv \binom{2a}{a}\big(\frac{3}{\ell_0}\big)^a\sigma_a \pmod{3^{a+1}}$ since every term with $j < a$ vanishes. This surviving term already carries a factor of $3^a$. If $a = 2$ then the binomial coefficient is $\binom{4}{2} = 6$ which supplies an additional factor of $3$. If $a \geq 3$, then since $N = 3$, it follows by definition that $\xi_i \equiv 1$ and $\eta_i \equiv i$ modulo $3$ respectively. Hence $\sigma_a \equiv \sum_i f_i i^a \pmod 3$, and likewise $\sigma_1 \equiv \sum_i f_i i$ and $\sigma_2 \equiv \sum_i f_i i^2$ modulo $3$. By Fermat's little theorem, $i^a \equiv i \pmod 3$ when $a$ is odd and $i^a \equiv i^2 \pmod 3$ when $a$ is even. Therefore $\sigma_a$ is congruent modulo $3$ to $\sigma_1$ or $\sigma_2$ according to the parity of $a$. Both of these vanish since $a \geq 3$, so $3$ divides $\sigma_a$ and we conclude that either way, $3^{a+1}$ divides $M$.
\end{proof}

We are now finally ready to prove one of our main results establishing strong restrictions on $N$.

\theorem\label{theorem3.4}
Let $A$ be an $N$-Koszul Artin-Schelter regular algebra of global dimension $d$ and GK dimension $m$. If $N > 2$, then $N = 3$ and $m = 3$.

\begin{proof}
Write $m = 2a + 1$ with $a \geq 1$ as in Lemma \ref{lemma3.1}, and let $M = f(1)$ as in Remark \ref{remark3.3}. By Proposition \ref{prop3.2}, $N$ is either an odd prime or a power of two. If $N = p$ is an odd prime with $p \geq 5$, then Proposition \ref{prop3.2} gives $v_p(M) = \frac{2a}{p-1} < a$, which contradicts Lemma \ref{lemma3.3}, since $N^a \mid M$ requires $v_p(M) \geq a$. If $N$ is a power of two, then $v_2(N) \geq 2$, so Lemma \ref{lemma3.3} requires $v_2(M) \geq av_2(N) \geq 2a$, while Proposition \ref{prop3.2} gives $v_2(M) = a$, again a contradiction. Thus $N = 3$. In this case Proposition \ref{prop3.2} gives $v_3(M) = a$, so the last assertion of Lemma \ref{lemma3.3} forces $a = 1$. Hence the GK dimension of $A$ is $m = 2a + 1 = 3$.
\end{proof}

\section{The number of generators}

Let $A$ be an N-Koszul AS regular algebra of global dimension $d$ and GK dimension $m$. By Theorem~\ref{theorem3.4}, $N=3$ and
$\operatorname{GKdim} A=3$. In this section we prove that
$s=\dim_{\mathbb K} A_1=2$. We use this in Section~\ref{sec:cubic-length} to show that $d=3$.

In Section~3, we multiplied the three rotations of the reduced
characteristic polynomial $p_0(t)$ to obtain the norm identity.
Here we use the fact that none of the three factors vanishes
in the open unit disk. Let $\zeta=\zeta_3$ be a primitive cube
root of unity, let $\mathbb D=\{t\in\mathbb C:|t|<1\}$, and set
\[
\rho(t)=t\frac{f^*(t^3)}{f(t^3)}.
\]
Since $(\zeta^j t)^3=t^3$, equation~(\ref{eq6}) gives
\begin{equation}\label{eq:rotated-p0}
p_0(\zeta^j t)=f(t^3)\bigl(1-\zeta^j\rho(t)\bigr),
\qquad j=0,1,2,
\end{equation}
wherever $f(t^3)\ne0$. If $\rho(t)=\zeta^{-j}$ for some
$t\in\mathbb D$, then \eqref{eq:rotated-p0} gives
$p_0(\zeta^j t)=0$. This is impossible since $\zeta^j t\in\mathbb D$,
and every root of $p_0(t)$ lies on the unit circle, since $p_0(t)$
divides $p(t)$ which is a product of cyclotomic polynomials.

If $f(t^3)=0$, then $t\ne0$ because $f(0)=1$, and
$f^*(t^3)\ne0$ because $f(t)$ and $f^*(t)$ are coprime. Thus $\rho(t)$
has a pole at $t$, where it takes the value $\infty$ as a map
to the Riemann sphere. In particular, $\rho(t)$ omits
$1,\zeta,\zeta^2$ on $\mathbb D$ and is holomorphic as a map
from $\mathbb D$ to the punctured sphere
\[
Y=\mathbb P^1(\mathbb C)\setminus\{1,\zeta,\zeta^2\}.
\]

Since $f(t),f^*(t)\in\mathbb Z[t]$ and $f(0)=1$, the Taylor coefficients
of $\rho(t)$ at zero are integers. Moreover,
\[
\rho(0)=0,\qquad \rho'(0)=f^*(0)=s,
\]
where the last equality follows by comparing the coefficient
of $t$ in (\ref{eq6}) with $p_0(t)=1-st+O(t^3)$. Lifting $\rho(t)$ through
the universal covering map of $Y$ gives a holomorphic self-map
of $\mathbb D$ fixing zero, to which we can apply Schwarz's lemma.
The next lemma shows that a sufficiently sharp covering estimate
gives both $s\leq3$ and uniqueness in the case $s=3$.

\begin{lemma}\label{lem:slope-rigidity}
Let $\varpi:\mathbb D\to Y$ be the universal covering map
normalized by $\varpi(0)=0$ and $\varpi'(0)=C>0$.
Suppose $C<(1+\sqrt{145})/4$. Then every holomorphic map
$\rho:\mathbb D\to Y$ with $\rho(0)=0$, integer Taylor
coefficients at zero, and $\rho'(0)>0$ satisfies
$\rho'(0)\leq3$. Furthermore, there is at most one such map
satisfying $\rho'(0)=3$.
\end{lemma}

\begin{proof}
Since $\mathbb D$ is simply connected, $\rho$ lifts through
$\varpi$ to a holomorphic map $\psi:\mathbb D\to\mathbb D$
with $\psi(0)=0$. By Schwarz's lemma and the chain rule,
\[
\rho'(0)=|\rho'(0)|
=|\varpi'(\psi(0))|\,|\psi'(0)|
=C|\psi'(0)|
\leq C<\frac{1+\sqrt{145}}4<4.
\]
Since $\rho'(0)$ is an integer, it follows that $\rho'(0)\leq3$.

It remains to prove uniqueness when $\rho'(0)=3$.
For such a map, Schwarz's lemma gives $|\psi(t)|\leq |t|$.
Thus $F(t)=\psi(t)/t$ extends holomorphically to the disk
and satisfies $|F(t)|\leq1$. At zero,
\[
F(0)=\lim_{t\to0}\frac{\psi(t)-\psi(0)}{t}
=\psi'(0)=\frac3C.
\]

Write $F(t)=a+\sum_{m\geq1}b_m t^m$, where $a=3/C$.
Fix $n\geq1$ and let $\omega=e^{2\pi i/n}$. Since
\[
\frac1n\sum_{k=0}^{n-1}\omega^{km}
=
\begin{cases}
1,& n\mid m,\\
0,& n\nmid m,
\end{cases}
\]
averaging over the rotations $t\mapsto\omega^k t$ removes
all terms whose degrees are not multiples of $n$. Thus
\[
\frac1n\sum_{k=0}^{n-1}F(\omega^k t)
=a+b_nt^n+b_{2n}t^{2n}+\cdots
=G(t^n),
\]
where $G(w)=a+b_nw+b_{2n}w^2+\cdots$ is holomorphic on
$\mathbb D$. The average has modulus at most one by the
triangle inequality. Since every $w\in\mathbb D$ has an $n$th
root in $\mathbb D$, it follows that $|G(w)|\leq1$ throughout
the disk. If $G$ is nonconstant, Schwarz--Pick at zero gives
\begin{equation}\label{eq:lift-coefficient-bound}
|b_n|=|G'(0)|\leq1-|G(0)|^2=1-\frac9{C^2}.
\end{equation}
The same inequality is immediate if $G$ is constant. Now suppose that two distinct maps $\rho_1,\rho_2$ satisfy the
hypotheses of the lemma and have $\rho_1'(0)=\rho_2'(0)=3$.
Since both maps vanish at zero and have the same derivative
there, the first index $j$ at which their Taylor coefficients
differ satisfies $j\geq2$. Thus
\[
\rho_1(t)-\rho_2(t)=\delta t^j+O(t^{j+1}),
\]
where $\delta =[t^j]\rho_1 - [t^j]\rho_2 $ is a nonzero integer.

Let $H$ be the local inverse of $\varpi$ with $H(0)=0$.
Both lifts satisfy $\psi_i=H\circ\rho_i$ near zero.
The linear term of $H$ is $z/C$, since
$H'(0)=1/\varpi'(0)=1/C$. For each $k\geq2$, the difference
$\rho_1(t)^k-\rho_2(t)^k$ factors as $\rho_1(t)-\rho_2(t)$
times a function vanishing at zero. Thus the nonlinear terms
of $H$ contribute only in degrees at least $j+1$.
Dividing by $t$, we obtain
\[
\frac{\psi_1(t)}{t}-\frac{\psi_2(t)}{t}
=\frac{H(\rho_1(t))-H(\rho_2(t))}{t}
=\frac{\delta}{C}t^{j-1}+O(t^j).
\]
Since $j-1\geq1$, the bound \eqref{eq:lift-coefficient-bound}
applies to the coefficient of $t^{j-1}$ in each lift quotient.
The triangle inequality then gives
\[
\begin{aligned}
\frac{1}{C}
&\leq \frac{|\delta|}{C}
= \frac{\bigl|[t^j]\rho_1(t)-[t^j]\rho_2(t)\bigr|}{C}\\
&= \left|
[t^{j-1}]\left(\frac{\psi_1(t)}{t}\right)
-
[t^{j-1}]\left(\frac{\psi_2(t)}{t}\right)
\right|\\
&\leq
\left|[t^{j-1}]\left(\frac{\psi_1(t)}{t}\right)\right|
+
\left|[t^{j-1}]\left(\frac{\psi_2(t)}{t}\right)\right|\\
&\leq 2\left(1-\frac{9}{C^2}\right).
\end{aligned}
\]
This is, however, a contradiction since $C<(1+\sqrt{145})/4$ implies
$2(1-9/C^2)<1/C$. Hence, there is at most one such map satisfying
$\rho'(0)=3$, establishing uniqueness.
\end{proof}

\begin{lemma}\label{lem:covering-estimate}
The normalized cover in Lemma~\ref{lem:slope-rigidity} satisfies
$C<(1+\sqrt{145})/4$.
\end{lemma}

\begin{proof}
Let $\mathbb H=\{\tau\in\mathbb C:\operatorname{Im}\tau>0\}$.
We use the classical modular lambda function
\[
\lambda(\tau)=\frac{\theta_2(\tau)^4}{\theta_3(\tau)^4},
\qquad \tau\in\mathbb H,
\]
where
\[
\theta_2(\tau)=\sum_{n\in\mathbb Z}e^{\pi i\tau(n+1/2)^2},
\qquad
\theta_3(\tau)=1+2\sum_{n\geq1}e^{\pi i\tau n^2}.
\]
The map $\lambda:\mathbb H\to\mathbb C\setminus\{0,1\}$ is a
universal covering \cite[Ch.~7, \S\S~3.4--3.5]{Ahlfors79}.
To compute $C$, we use $\lambda$ to construct a universal
covering from $\mathbb D$ to $Y$ that sends $0$ to $0$.

Set $\tau_0=e^{i\pi/3}=\frac12+i\frac{\sqrt3}{2}$ and
write $L=\lambda(\tau_0)$. The transformation formulas are
\[
\lambda(\tau+1)=\frac{\lambda(\tau)}{\lambda(\tau)-1},
\qquad
\lambda(-1/\tau)=1-\lambda(\tau).
\]
Since $u\mapsto u/(u-1)$ is its own inverse, the first formula
also gives $\lambda(\tau-1)=\lambda(\tau)/(\lambda(\tau)-1)$.
Now $\tau_0^2-\tau_0+1=0$, so $-1/\tau_0=\tau_0-1$. Hence
\[
1-L=\lambda(-1/\tau_0)=\lambda(\tau_0-1)=\frac{L}{L-1}.
\]
Rearranging yields $L^2-L+1=0$, and thus $L(1-L)=1$.

To identify $Y$ with the codomain of $\lambda$, consider the
M\"obius map
\[
M(z)=-\zeta\frac{z-1}{z-\zeta^2},
\qquad \zeta=e^{2\pi i/3}.
\]
This map sends the punctures $1,\zeta,\zeta^2$ to
$0,1,\infty$, respectively. Moreover, $M(0)=-\zeta^2=e^{i\pi/3}$
is one of the two roots of $u^2-u+1$. If $M(0)\ne L$, replace
$M$ by $1-M$, which interchanges the two roots. In either case,
$M(0)=L$ and $|M'(0)|=|1-\zeta^2|=\sqrt3$.

To change the domain from $\mathbb D$ to $\mathbb H$, take
the biholomorphism
\[
h(t)=\operatorname{Re}\tau_0+
i\operatorname{Im}\tau_0\,\frac{1+t}{1-t}.
\]
It satisfies $h(0)=\tau_0$ and
$|h'(0)|=2\operatorname{Im}\tau_0=\sqrt3$. We can now compose
the three maps:
\[
\mathbb D\xrightarrow{\,h\,}\mathbb H
\xrightarrow{\,\lambda\,}\mathbb C\setminus\{0,1\}
\xrightarrow{\,M^{-1}\,}Y.
\]
The resulting universal covering sends $0$ to $0$, since
$\lambda(h(0))=L=M(0)$. It differs from $\varpi$ only by
precomposition with a rotation of $\mathbb D$: the two
universal coverings differ by a disk automorphism fixing $0$.
Their derivatives at zero therefore have the same modulus.
By the chain rule,
\[
C=\frac{|\lambda'(\tau_0)|\,|h'(0)|}{|M'(0)|}
=|\lambda'(\tau_0)|.
\]
The classical derivative identity \cite[Sections 20.7 and 23.15]{DLMF}\[
\lambda'(\tau)=\pi i\,\theta_3(\tau)^4
\lambda(\tau)\bigl(1-\lambda(\tau)\bigr)
\]
now gives $C=\pi|\theta_3(\tau_0)|^4$, since $L(1-L)=1$.

It remains to estimate $\theta_3(\tau_0)$. Put
$\kappa=e^{-\pi\sqrt3/2}$. Since $\pi\sqrt3/2>2.71>\log 15$, we have $\kappa<1/15$. Since
$e^{\pi i\tau_0}=i\kappa$, we have
\[
\theta_3(\tau_0)
=1+2i\kappa+2\sum_{n\geq2}(i\kappa)^{n^2}.
\]
The exponents in the tail are $4,9,16,\ldots$, with successive
gaps at least five. Thus the tail has absolute sum at most
$2\kappa^4/(1-\kappa^5)$. Also,
$|1+2i\kappa|=\sqrt{1+4\kappa^2}\leq1+2\kappa^2$.
Using $\kappa<1/15$ and $\pi<22/7$, we obtain
\[
C<
\frac{22}{7}
\left(1+\frac{2}{15^2}
+\frac{2}{15^4(1-15^{-5})}\right)^4
<\frac{163}{50}
<\frac{1+\sqrt{145}}{4}.
\]
For the last inequality, $(1+\sqrt{145})/4$ is the positive
root of $2x^2-x-18$, and this polynomial takes the negative
value $-3/625$ at $x=163/50$.

\end{proof}

\begin{proposition}\label{prop:two-generators}
Let $A$ be an $N$-Koszul Artin--Schelter regular algebra
of global dimension $d$. Then $\dim_{\mathbb K} A_1=2$.
\end{proposition}

\begin{proof}
By Theorem~\ref{theorem3.4}, $N=3$. Applying
Lemmas~\ref{lem:slope-rigidity} and~\ref{lem:covering-estimate}
to the map $\rho$ constructed at the start of this section gives
$s=\rho'(0)\leq3$. Since $s\geq2$, it remains to exclude $s=3$.
Suppose, for contradiction, that $s=3$.

Consider the infinite product
\begin{equation}\label{eq:jacobi-product}
w_\infty(t)=\prod_{\substack{m\geq1\\3\nmid m}}(1-t^m)^3.
\end{equation}
The logarithms of its factors converge normally on $\mathbb D$,
so $w_\infty(t)$ is holomorphic and nonvanishing there.
Differentiating the Fourier series and the infinite product for
$\theta_1(z,q)$ with respect to $z$ at $z=0$
\cite[Eqs.~(20.2.1) and~(20.5.1)]{DLMF} gives
\[
\frac{\partial\theta_1}{\partial z}(0,q)
=2q^{1/4}\sum_{j\geq0}(-1)^j(2j+1)q^{j(j+1)}
=2q^{1/4}\prod_{m\geq1}(1-q^{2m})^3.
\]
Canceling $2q^{1/4}$ and setting $t=q^2$ yields Jacobi's identity
\begin{equation}\label{eq:jacobi-identity}
\prod_{m\geq1}(1-t^m)^3
=\sum_{j\geq0}(-1)^j(2j+1)t^{j(j+1)/2},
\qquad |t|<1.
\end{equation}
The exponents $j(j+1)/2$ are congruent to $0$ or $1$ modulo $3$.
To obtain $w_\infty(t)$ from the product in \eqref{eq:jacobi-identity},
we divide by $\prod_{m\geq1}(1-t^{3m})^3$. Its reciprocal is a
series in $t^3$ with integer coefficients and constant term $1$.
Thus the division preserves the two residue classes and leaves
the constant and linear terms $1-3t$ unchanged. Hence
\[
w_\infty(t)=u(t^3)-t v(t^3),
\qquad u(0)=1,\quad v(0)=3,
\]
where $u(t)$ and $v(t)$ have integer Taylor coefficients.

Set $\rho_\infty(t)=t v(t^3)/u(t^3)$. Just as in
\eqref{eq:rotated-p0}, the nonvanishing of
$w_\infty(\zeta^j t)$ for $j=0,1,2$ shows that
$\rho_\infty(t)$ omits $1,\zeta,\zeta^2$. At a zero of $u(t^3)$,
the numerator cannot vanish, since otherwise $w_\infty(t)=0$.
Thus $\rho_\infty$ is holomorphic as a map from $\mathbb D$ to
$Y$. It has integer Taylor coefficients, $\rho_\infty(0)=0$,
and $\rho_\infty'(0)=3$. Uniqueness in Lemma~\ref{lem:slope-rigidity}
therefore gives $\rho(t)=\rho_\infty(t)$.

Since $p_0(t)=f(t^3)(1-\rho(t))$ and
$w_\infty(t)=u(t^3)(1-\rho_\infty(t))$, equality of the maps gives
\[
\ell(t)=\frac{p_0(t)}{w_\infty(t)}
=\frac{f(t^3)}{u(t^3)}
\]
near zero. In particular, $\ell(\zeta t)=\ell(t)$.

We now use the reason for retaining only the factors with
$3\nmid m$ in \eqref{eq:jacobi-product}. For such an $m$,
the numbers $\zeta^{jm}$ run through all three cube roots
of unity as $j$ runs from $0$ to $2$. Hence
\[
\prod_{j=0}^2(1-\zeta^{jm}t^m)^3=(1-t^{3m})^3.
\]
Multiplying over the retained factors gives
$\prod_{j=0}^2 w_\infty(\zeta^j t)=w_\infty(t^3)$.
Dividing the $p=3$ case of~(\ref{eq8}) by this identity and using
$\ell(\zeta t)=\ell(t)$ near zero gives
\begin{equation}\label{eq:norm-quotient}
\ell(t)^3
=\prod_{j=0}^2\ell(\zeta^j t)
=\frac{\prod_{j=0}^2p_0(\zeta^j t)}
       {\prod_{j=0}^2w_\infty(\zeta^j t)}
=\frac{p_0(t^3)}{w_\infty(t^3)}
=\ell(t^3).
\end{equation}
Since $\ell(0)=1$, suppose that $ct^k$ is the first nonconstant
term in the Taylor series of $\ell$ at zero, with $c\ne0$ and
$k\geq1$. Then the coefficient of $t^k$ in $\ell(t)^3$ is $3c$,
whereas the coefficient of $t^k$ in $\ell(t^3)$ is zero, since
its first nonconstant term has degree $3k>k$. This contradicts
\eqref{eq:norm-quotient}. Thus $\ell(t)=1$ near zero. Since
$\ell(t)=p_0(t)/w_\infty(t)$, the functions $p_0(t)$ and $w_\infty(t)$ agree
near zero and therefore have the same Taylor series at zero.

Since $p_0(t)$ and $w_\infty(t)$ agree near zero and both equal $1$
at zero, their logarithmic derivatives also agree near zero.
For $w_\infty(t)$, logarithmic differentiation of the product
\eqref{eq:jacobi-product} gives
\[
-t\frac{w_\infty'(t)}{w_\infty(t)}
=3\sum_{\substack{m\geq1\\3\nmid m}}
  \frac{m t^m}{1-t^m}
=3\sum_{\substack{m\geq1\\3\nmid m}}
  m\sum_{k\geq1}t^{mk}.
\]
Thus the term indexed by $m$ contributes $3m$ to the coefficient
of $t^n$ exactly when $m\mid n$, so
\[
[t^n]\left(-t\frac{w_\infty'(t)}{w_\infty(t)}\right)
=3\sum_{\substack{m\mid n\\3\nmid m}}m.
\]
For $n$ a power of two, the divisor $m=n$ alone contributes
$3n$. Hence these coefficients are unbounded.

On the other hand, recall that $\ell_0=\deg p_0(t)$.
Write $p_0(t)=\prod_{j=1}^{\ell_0}(1-\lambda_j t)$,
where the $\lambda_j$ are the inverse roots of $p_0(t)$, counted
with multiplicity. Then
\[
-t\frac{p_0'(t)}{p_0(t)}
=\sum_{j=1}^{\ell_0}\frac{\lambda_j t}{1-\lambda_j t}
=\sum_{n\geq1}\left(\sum_{j=1}^{\ell_0}\lambda_j^n\right)t^n.
\]
Since $|\lambda_j|=1$ for each $j$, every coefficient has
modulus at most $\ell_0$. This contradicts the unboundedness of
the corresponding coefficients for $w_\infty(t)$. Thus $s\ne3$,
and since $2\leq s\leq3$, we conclude that $s=2$.
\end{proof}

\section{The length of the cubic resolution}\label{sec:cubic-length}

By Theorem~\ref{theorem3.4} and Proposition~\ref{prop:two-generators}, $A$ is
$3$-Koszul with $\dim_{\mathbb K} A_1=2$ and $\operatorname{GKdim}A=3$.
Even with two generators, the numerical constraints from
Section~3 allow formal cubic resolutions of arbitrarily large
length. For each $L\geq2$, the polynomial
\[
p_L(t)=(1-t)^2(1-t^2)\sum_{j=0}^{L-1}t^{3j}
\]
has the shifts and positive Betti ranks of a formal cubic
resolution of length $2L+1$. Its reciprocal
\[
\frac{1}{p_L(t)}
=\frac{1+t+t^2}{(1-t)(1-t^2)(1-t^{3L})}
\]
has nonnegative integral coefficients whose cumulative sum grows
on the order of $n^3$. To rule out $d>3$, we study how the cubic relations overlap in the minimal resolution.

Throughout this section, we use the presentation $A=T(V)/(R)$ from
Section~2, with $V=A_1$ and
$R\subseteq V^{\otimes3}$. The overlap spaces are defined in
\eqref{eq4}; in particular,
$W_4=(R\otimes V)\cap(V\otimes R)$. Write $r=\dim_{\mathbb K} R$,
$w=\dim_{\mathbb K} W_4$, and $a_i=\dim_{\mathbb K} A_i$. We extend scalars to an algebraic closure, still denoted by $\mathbb K$.
Extension of scalars preserves the Hilbert function, the GK dimension, the global dimension, and the exactness of the resolution. It also preserves the overlap
dimensions and the vanishing of both socles, since the relevant
intersections and kernels commute with extension of scalars.
For tensor subspaces we use juxtaposition: for example,
$RV=R\otimes V\subseteq V^{\otimes4}$.

We argue by contradiction and assume $d > 3$. Proposition~\ref{prop:common-pair-support} below then forces $(r,w)$ to be one of $(2,2)$, $(3,3)$, and $(4,5)$, and it gives a subspace $Q \subset V^{\otimes 2}$ of dimension two or three with $R \subset QV \cap VQ$. We then exclude every possibility for $Q$, in each case by producing nonzero overlaps in arbitrarily large degree or by contradicting exactness in degree five. Hence $d > 3$ is impossible, and Lemma~\ref{lemma3.1} gives $d = 3$.

AS regularity gives two restrictions on $R$ that we will use repeatedly. First, $R$ contains no pure cube, since $x^{\otimes 3} \in R$ for nonzero $x \in V$ would give $x^{\otimes n} \in W_n$ nonzero for every $n \geq 3$, contrary to $W_n = 0$ for all sufficiently large $n$, which follows from finite global dimension. Second, $uV \subseteq R$ and $Vu \subseteq R$ are impossible for nonzero $u \in V^{\otimes 2}$, since $A_2 \cong V^{\otimes 2}$ as the defining relations are cubic, and the class of $u$ in $A_2$ would then be a nonzero right or left socle element.

\begin{lemma}\label{lem:last-letter-projection}
For a line $f\subset V$, let $Q_f$ be the image of $R$ under
contraction in the last factor by a covector with kernel $f$.
Put $c_i(f)=\dim_{\mathbb K}(A/Af)_i$. There is an isomorphism of graded
left $A$-modules
\begin{equation}\label{eq:last-letter-projection}
(A/Af)_{\geq1}\cong (A/AQ_f)(-1).
\end{equation}
In particular,
\begin{equation}\label{eq:projection-counts}
\begin{aligned}
c_3(f)&=4-\dim_{\mathbb K} Q_f, & c_4(f)&=8-\dim_{\mathbb K}(R+VQ_f),\\
a_i-a_{i-1}&\leq c_i(f), & c_{i+1}(f)&\leq2c_i(f)
\qquad(i\geq1).
\end{aligned}
\end{equation}
The sequence $c_i(f)$ is unbounded.
\end{lemma}

\begin{proof}
Let $\alpha \in V^*$ have kernel $f$ and choose $e \in V$ with $\alpha(e) = 1$. Then $V = \mathbb K e \oplus f$, so every class in $(A/Af)_{n+1}$ is represented by $ae$ with $a \in A_n$. The map
\[
A_n \longrightarrow (A/Af)_{n+1}, \qquad a \mapsto ae
\]
is surjective, and for $n \geq 2$ its kernel is $A_{n-2}Q_f$, since the three consecutive factors inside $a$ impose the relations of $A$ and the final three consecutive factors impose $Q_f$ on the last two letters of $a$. This gives \eqref{eq:last-letter-projection}. The two equalities are the cases $n = 2$ and $n = 3$, since $(A/AQ_f)_2 \cong V^{\otimes 2}/Q_f$ and $(A/AQ_f)_3 \cong V^{\otimes 3}/(R + VQ_f)$.

The first inequality follows because $(A/Af)_i$ is the cokernel
of right multiplication by a generator of $f$ from $A_{i-1}$
to $A_i$. The second follows from generation in degree one.
Lastly, if $c_i(f)$ were bounded, then $a_i = O(i)$, contrary to
$\operatorname{GKdim} A = 3$.
\end{proof}

\begin{lemma}\label{lem:binary-two-plane}
Let $Q\subset V^{\otimes2}$ have dimension two. For $n\geq2$, put
\[
Z_n(Q)=\bigcap_{i=0}^{n-2}
V^{\otimes i}\otimes Q\otimes V^{\otimes(n-2-i)}.
\]
Then $\dim_{\mathbb K} Z_3(Q)\leq2$. If equality holds, then
$\dim_{\mathbb K} Z_n(Q)=2$ for every $n\geq2$.
\end{lemma}

\begin{proof}
For $\alpha \in V^*$, let $c_\alpha \colon Q \to V$ be contraction in the first factor by $\alpha$. If every $c_\alpha$ has rank at most one, then either the $c_\alpha$ have a common nonzero kernel or their images lie in a common line, since two rank-one maps with independent images and independent defining covectors have a sum of rank two. The common kernel is zero, since a tensor contracted to zero by every covector is zero. Hence the images lie in a line $\mathbb K b$, so $Q = V \otimes \mathbb K b$ and $Z_n(Q) = V \otimes (\mathbb K b)^{\otimes (n-1)}$ for all $n \geq 2$.

Otherwise some $c_\alpha$ has rank two, hence is an isomorphism $Q \to V$ since both spaces are two-dimensional. Choose $x \in V$ with $\alpha(x) = 1$ and let $y$ span $\ker\alpha$. Then $x, y$ is a basis of $V$ with $\alpha = x^*$, so contraction against $x^*$ is the isomorphism $c_\alpha \colon Q \to V$. Then
\[
Q = \{x \otimes v + y \otimes Mv : v \in V\}
\]
for a linear map $M \colon V \to V$. Let $M_1$ denote $M$ acting on the first tensor factor, so $M_1 = M \otimes \mathrm{id}$ on $V^{\otimes 2}$ and $M_1 = M \otimes \mathrm{id}^{\otimes (n-1)}$ on $V^{\otimes n}$. The elements of $QV$ have the form $x \otimes z + y \otimes M_1 z$ with $z \in V^{\otimes 2}$. Since $VQ = x \otimes Q \oplus y \otimes Q$, such an element lies in $VQ$ precisely when both $z$ and $M_1 z$ lie in $Q$. Contracting the first factor against $x^*$ therefore injects $Z_3(Q)$ into $Q$, so $\dim_{\mathbb K} Z_3(Q) \leq 2$, with equality if and only if $M_1 Q \subseteq Q$.

In the equality case, $M_1$ preserves $Z_n(Q)$ for every $n \geq 2$, since $M_1 Q \subseteq Q$ preserves the condition on the first pair and the remaining pair conditions do not involve the first factor. The map
\[
Z_n(Q) \longrightarrow Z_{n+1}(Q), \qquad z \mapsto x \otimes z + y \otimes M_1 z
\]
is then an isomorphism, since its image satisfies every pair condition and contracting the first factor against $x^*$ recovers $z$. In particular $\dim_{\mathbb K} Z_n(Q) = 2$ for every $n \geq 2$, which proves the assertion.
\end{proof}

\begin{proposition}\label{prop:common-pair-support}
Suppose $d > 3$. Write $r = \dim_{\mathbb K} R$, $w = \dim_{\mathbb K} W_4$, and $a_i = \dim_{\mathbb K} A_i$. Let $S_1$ and $S_2$ be the smallest subspaces of $V^{\otimes 2}$ with $R \subseteq S_1V$ and $R \subseteq VS_2$. For a generic line $f \subset V$, we have
\begin{equation}\label{eq:projection-equality-cases}
(r,w) \in \{(2,2), (3,3), (4,5)\}, \qquad c_4(f) = 2c_3(f).
\end{equation}
Moreover $S_1 = S_2 = Q_f$. In particular,
\begin{equation}\label{eq:common-pair-support}
R \subseteq Q_fV \cap VQ_f.
\end{equation}
\end{proposition}
\begin{proof}
Suppose $d > 3$. By Lemma~\ref{lemma3.1}, $d \geq 5$, so $b = \dim_{\mathbb K} W_6 > 0$ since the minimal resolution has nonzero terms through degree $d$. Comparing coefficients in $p(t)h_A(t) = 1$, with
\[
p(t) = 1 - 2t + rt^3 - wt^4 + bt^6 + O(t^7),
\]
gives
\begin{equation}\label{eq:low-degree-hilbert}
\begin{aligned}
a_3 &= 8 - r, & a_4 - a_3 &= 8 - 3r + w,\\
a_5 &= 32 - 12r + 4w, & a_6 &= 64 - 32r + r^2 + 12w - b.
\end{aligned}
\end{equation}
Every $a_i$ is positive since $A$ is generated in degree one and infinite dimensional. If $r = 3$ then $a_6 = 12w - b - 23 > 0$ and $b \geq 1$ give $w \geq 3$. If $r = 4$ then $a_5 = 4w - 16 > 0$ gives $w \geq 5$. Since $b = \dim_{\mathbb K} W_6 > 0$ and $W_{n+1} \subseteq W_n \otimes V$ for every $n$, we have $W_n \neq 0$ for $n \leq 6$, so $w = \dim_{\mathbb K} W_4 \geq 1$. If $w = 1$, then $W_4 = \mathbb K T$ for some nonzero $T \in V^{\otimes 4}$, a nonzero element of $W_5 \subseteq VW_4 \cap W_4V$ gives $x \otimes T = T \otimes y \neq 0$ for some $x, y \in V$. Successive tensor cancellation makes $T$ a pure fourth power, which would put a nonzero pure cube in $R$ which is a contradiction by the discussion above. Therefore $w \geq 2$ in general.

For a line $\ell \subset V$, let $c_\ell \colon R \to V^{\otimes 2}$ be the last-factor contraction from Lemma~\ref{lem:last-letter-projection}, and put
\[
Q_\ell = c_\ell(R),
\qquad
U_\ell = \{u \in V^{\otimes 2} : u \otimes \ell \subseteq R\}.
\]
Then $\ker c_\ell = U_\ell \otimes \ell$. Let $\rho$ be the maximum rank of $c_\ell$ as $\ell$ varies. On the nonempty open set where this rank is attained, $\dim_{\mathbb K} Q_\ell = \rho$ and $\dim_{\mathbb K} U_\ell = r - \rho$. If $\rho = 4$, then $c_3(\ell) = 0$ for generic $\ell$ by \eqref{eq:projection-counts}, from which it follows that $c_i(\ell) = 0$ for all $i \geq 3$, contradicting the unboundedness of $c_i(\ell)$ in Lemma~\ref{lem:last-letter-projection}. Thus $\rho \leq 3$.

For distinct lines $f, h$, we have $U_f \cap U_h = 0$. A nonzero element $u$ in the intersection would give $uV \subseteq R$, since $f + h = V$. If $g$ is distinct from both $f$ and $h$, contraction at $g$ sends $U_f \otimes f$ and $U_h \otimes h$ onto $U_f$ and $U_h$, respectively. Choosing $f, g, h$ distinct and generic, which is possible since maximum rank is attained on an open dense set of lines, we obtain
\[
U_f \oplus U_h \subseteq Q_g,
\qquad\text{so}\qquad 2(r - \rho) \leq \rho.
\]
In particular $r \leq \frac{3}{2}\rho \leq \frac{9}{2}$, so $r \leq 4$ since $r$ is an integer. Also, for generic $f$, \eqref{eq:projection-counts} and \eqref{eq:low-degree-hilbert} give
\[
8 - 3r + w = a_4 - a_3 \leq c_4(f) \leq 2c_3(f) = 8 - 2\rho,
\]
so $w \leq 3r - 2\rho$. If $r \leq 1$, then $2r \leq 3\rho$ and $\rho \leq r$ force $\rho = r$, giving $w \leq 1$, contradicting $w\geq 2$ proved above. Thus $2 \leq r \leq 4$. The same rank bound gives $\rho = 2$ for $r = 2$ and $\rho = 3$ for $r = 4$. For $r = 3$, the rank bounds yield $\rho = 2$ or $\rho = 3$.

Suppose $r = 3$ and $\rho = 2$. Fix distinct generic lines $f$ and $h$ and put $U = U_f \oplus U_h$. Since $\dim_{\mathbb K} U_f = \dim_{\mathbb K} U_h = r - \rho = 1$, we have $\dim_{\mathbb K} U = 2$. For every generic line $g$ distinct from $f$ and $h$, the contraction argument above gives $U \subseteq Q_g$, and $\dim_{\mathbb K} Q_g = \rho = 2$, so $Q_g = U$. Choose two such lines $g_1$ and $g_2$ and a basis $e_1, e_2$ of $V$ dual to their defining covectors. Every element of $R$ then has the form $u_1 \otimes e_1 + u_2 \otimes e_2$ with $u_i$ the contraction at $g_i$, so $u_1, u_2 \in U$ and $R \subseteq U \otimes V$. Since $W_4 = RV \cap VR$ and $VR \subseteq VUV$, we have
\[
W_4 \subseteq (R \cap VU)V = (R \cap Z_3(U))V,
\]
where the equality uses $R \subseteq U \otimes V$, so an element of $R$ lying in $VU$ has both consecutive pairs in $U$, so
\[
3 \leq w = \dim_{\mathbb K} W_4 \leq \dim_{\mathbb K}(R \cap Z_3(U)) \cdot \dim_{\mathbb K} V = 2\dim_{\mathbb K}(R \cap Z_3(U)).
\]
where $w\geq 3$ since $r=3$. Hence $\dim_{\mathbb K}(R \cap Z_3(U)) \geq 2$. Lemma~\ref{lem:binary-two-plane} therefore gives $\dim_{\mathbb K} Z_3(U) = 2$ and $Z_3(U) \subseteq R$. The same lemma gives $Z_n(U) \neq 0$ for every $n \geq 3$. Since each three consecutive factors of a tensor in $Z_n(U)$ satisfies the two pair conditions defining $Z_3(U) \subseteq R$, we have $Z_n(U) \subseteq W_n$. This contradicts $W_n = 0$ for all sufficiently large $n$, which follows from finite global dimension. Thus $\rho = 2$ for $r = 2$ and $\rho = 3$ for $r = 3$ and $r = 4$.  Applying the argument to the opposite algebra $A^{\mathrm{op}}$ gives the same ranks for first-factor contractions.

We now determine $w$ and show $c_4 = 2c_3$. For a generic line $f$, write $c_i = c_i(f)$. If $r = 2$ or $3$, then $\rho = r$, so the bound $w \leq 3r - 2\rho = r$ and the earlier lower bounds give $w = r$. Consequently  \eqref{eq:projection-counts} and \eqref{eq:low-degree-hilbert} give $a_4 - a_3 = 8 - 2r = 2c_3$, forcing $c_4 = 2c_3$.

If $r = 4$, then \eqref{eq:low-degree-hilbert} gives $a_3 = 4$ and $a_4 - a_3 = w - 4$, and \eqref{eq:projection-counts} gives $c_3 = 1$. Since $a_2 = 4$ as well, right multiplication by a generator of $f$ from $A_2$ to $A_3$ has a one-dimensional kernel. Since the left socle vanishes, a nonzero element of this kernel has a nonzero left multiple in degree three. This multiple is still in the kernel of right multiplication by the same generator. Hence
\[
2c_3 \geq c_4 \geq a_4 - a_3 + 1 = w - 3 \geq 2c_3,
\]
where the last inequality uses $w \geq 5$. Thus $w = 5$ and $c_4 = 2c_3$, completing \eqref{eq:projection-equality-cases}.

Finally, substituting $c_4 = 2c_3$ into \eqref{eq:projection-counts} gives
\[
\dim_{\mathbb K}(R + VQ_f) = 2\dim_{\mathbb K} Q_f = \dim_{\mathbb K} VQ_f,
\]
so $R \subseteq VQ_f$. Let $Q'_g$ be the image of a generic first-factor contraction. The opposite argument gives $R \subseteq Q'_gV$. We have
\[
Q_f \subseteq S_1 \subseteq Q'_g \subseteq S_2 \subseteq Q_f.
\]
The inclusions $S_1 \subseteq Q'_g$ and $S_2 \subseteq Q_f$ hold by minimality of $S_1$ and $S_2$, using $R \subseteq Q'_gV$ and $R \subseteq VQ_f$. The inclusions $Q_f \subseteq S_1$ and $Q'_g \subseteq S_2$ hold since $R \subseteq S_1V$ contracts at the last factor into $S_1$, and $R \subseteq VS_2$ contracts at the first factor into $S_2$. Thus $S_1 = S_2 = Q_f$, proving \eqref{eq:common-pair-support}.
\end{proof}

We are now ready to prove the main result of the paper.

\begin{theorem}\label{thm:main-restated}
Let $A$ be an $N$-Koszul Artin-Schelter regular algebra of global dimension $d$ and GK dimension $m$. If $N > 2$, then $N = d = m = 3$. In particular, $\dim_{\mathbb K} A_1 = 2$ and $h_A(t) = \dfrac{1}{(1-t)^2(1-t^2)}$.
\end{theorem}

\begin{proof}
By Theorem~\ref{theorem3.4}, $N = 3$ and $m = 3$. By Proposition~\ref{prop:two-generators}, $\dim_{\mathbb K} A_1 = 2$. It remains to show $d = 3$. Suppose $d > 3$ and put $Q = S_1 = S_2$ as in Proposition~\ref{prop:common-pair-support}.

\noindent\emph{Case 1: $\dim_{\mathbb K} Q = 2$.}
Here $\rho = \dim_{\mathbb K} Q = 2$, so $r = 2$ by the rank computation in the proof of Proposition~\ref{prop:common-pair-support}. Then \eqref{eq:common-pair-support} gives $R \subseteq Z_3(Q)$, and both spaces have dimension two by Lemma~\ref{lem:binary-two-plane}, so $R = Z_3(Q)$. The same lemma gives nonzero $Z_n(Q)$ for all $n \geq 3$. Since every three consecutive factors satisfy both pair conditions, $Z_n(Q) \subseteq W_n$. Thus $W_n \neq 0$ for every $n \geq 3$, contradicting $W_n = 0$ for all sufficiently large $n$, which follows from finite global dimension.

\noindent\emph{Case 2: $\dim_{\mathbb K} Q = 3$ and $Q^\perp$ is not spanned by a tensor square.}
Here $\rho = \dim_{\mathbb K} Q = 3$, so $r = 3$ or $r = 4$ by the rank computation in the proof of Proposition~\ref{prop:common-pair-support}. Write $Q = \ker\phi$ and $D = T(V^*)/(\phi)$. If $\phi$ has rank two, choose an isotropic vector $x$ and a complementary vector $y$ in $V$. In the corresponding dual basis the relation is $XY = \gamma YX + \epsilon Y^2$. Here $\gamma \neq 0$ since $\phi$ has rank two and $\phi(x,x) = 0$, so both off-diagonal entries of $\phi$ in this basis are nonzero. Then $D$ is an Ore extension of $\mathbb K[Y]$, the normal words $Y^iX^j$ form a basis, and leading terms in $X$-degree show that $D$ is a domain. If $\phi$ has rank one with independent factors, the relation is $XY = 0$ and the same normal words form a basis. In either case $\dim_{\mathbb K} D_n = n+1$.

By \eqref{eq:common-pair-support}, $R^\perp$ contains $V^*\phi + \phi V^*$. Every placement of $\phi$ in degree at least three has a spare factor on one side, so the multiples of $V^*\phi + \phi V^*$ impose all such placements. Since $\dim_{\mathbb K} D_3 = 4$, the space $V^*\phi + \phi V^*$ has dimension four. If $r = 4$ it therefore equals $R^\perp$, and $W_n^* \cong D_n$ for $n \geq 3$, so $\dim_{\mathbb K} W_n = n+1$ for $n \geq 3$, contradicting $W_n = 0$ for all sufficiently large $n$, which follows from finite global dimension. If $r = 3$, there is one additional cubic relation $u$ in $D$ with nonzero image in $D_3$, and $W_n^* \cong (D/(u))_n$ for $n \geq 3$.

The element $u$ is regular on both sides. This is immediate when $D$ is a domain. When $XY = 0$, the coefficients of $X^3$ and $Y^3$ in $u$ are nonzero. Indeed the placements $V^*\phi + \phi V^*$ have zero coefficients on $X^3$ and $Y^3$, so vanishing of either coefficient in $u$ would make all of $R^\perp$ vanish on the corresponding pure cube and would put that cube in $R$. Comparing highest $X$-degree terms in right multiplication by $u$ and highest $Y$-degree terms in left multiplication by $u$ proves injectivity.

Since $w = 3$, we have $\dim_{\mathbb K}(D_1u + uD_1) = 5 - 3 = 2$. Each summand has dimension two by regularity, so $D_1u = uD_1$. Induction using generation in degree one gives $D_nu = uD_n$ for every $n$, so $u$ is normal and $(u)_n = uD_{n-3}$ for $n \geq 3$. Thus $\dim_{\mathbb K}(D/(u))_n = (n+1) - (n-2) = 3$ for all $n \geq 3$, so $W_n \neq 0$ for every $n \geq 3$, again contradicting $W_n = 0$ for all sufficiently large $n$, which follows from finite global dimension.

\noindent\emph{Case 3: $\dim_{\mathbb K} Q = 3$ and $Q^\perp$ is spanned by a tensor square.}
Choose $x, y$ with $Q = \langle xy, yx, y^2\rangle$. The last contraction with kernel $\mathbb K y$ has rank at most two, since its image lies in $Vy$ because $R \subseteq VQ$ and contracting $Q$ in the last factor by the covector killing $y$ lands in $\mathbb K y$. Rank two would give image $Vy$, so $Q_{\mathbb K y} = Vy$ and \eqref{eq:last-letter-projection} would give $(A/A\mathbb K y)_{\geq 1} \cong (A/A_+y)(-1)$. The map $A/A_+y \to A/Ay$ has kernel $Ay/A_+y \cong \mathbb K y$ concentrated in degree one, so the two quotients agree in degrees at least two and $c_i(\mathbb K y) = c_{i-1}(\mathbb K y)$ for $i \geq 3$, contrary to unboundedness. Hence the rank is at most one. The same holds at the first end by reversal.

Since $r \geq 3$ and both end contractions have rank at most one, their kernels have dimension at least two. These kernels are $R \cap Qy$ and $R \cap yQ$ since $R \subseteq VQ \cap QV$. In the respective three-dimensional spaces $Qy$ and $yQ$, they meet $\langle xy^2, y^3\rangle$ and $\langle y^2x, y^3\rangle$ nontrivially. As $y^3 \notin R$, we obtain relations $(x - \alpha y)y^2$ and $y^2(x - \beta y)$ for some $\alpha, \beta \in \mathbb K$. Thus the tensor $z = (x - \alpha y)y^3(x - \beta y)$ lies in $RV^{\otimes 2} \cap V^{\otimes 2}R$, since its first three factors and its last three factors lie in $R$. It does not lie in $VRV$. If it did, contracting the first factor by the covector killing $y$ would give $y^3(x - \beta y) \in RV$, and contracting the last factor by the same covector would then give $y^3 \in R$, which is impossible.

This contradicts cubic exactness in internal degree five. In the minimal resolution, the map $A_2 \otimes R \to A_4 \otimes V$ takes the class of the first four tensor factors \cite{Berger2001}. Its kernel consists of the elements of $V^{\otimes 2}R$ whose last-factor slices lie in $RV + VR$, since the class of the first four factors vanishes in $A_4$ exactly when those factors lie in $RV + VR$, the degree four relation space. Exactness therefore identifies its kernel with the incoming image $A_1 \otimes W_4$, so
\begin{equation}\label{eq:degree-five-exactness}
V^{\otimes 2}R \cap (RV^{\otimes 2} + VRV) = VW_4 \subseteq VRV.
\end{equation}
In particular, $RV^{\otimes 2} \cap V^{\otimes 2}R \subseteq VRV$. This contradicts the tensor $z$ constructed above, which lies in $RV^{\otimes 2} \cap V^{\otimes 2}R$ but not in $VRV$.

Therefore, all cases contradict $d > 3$. Thus $d = 3$ by Lemma~\ref{lemma3.1}. AS duality gives Betti ranks $(1,2,2,1)$, and hence
\[
p(t) = 1 - 2t + 2t^3 - t^4 = (1-t)^2(1-t^2),
\]
and $h_A(t) = \frac{1}{(1-t)^2(1-t^2)}$.
\end{proof}

\section*{Acknowledgments}
Generative AI tools, including Muse and GPT-6.2 Sol, were used to
explore proof strategies, help develop and refine parts of the
proofs, check mathematical arguments and computations, and improve
the exposition. The author independently verified all mathematical
arguments in the final manuscript and takes full responsibility for
its content.

\printbibliography

\end{document}